\pdfoutput=1
\documentclass[11pt]{amsart}

\usepackage[margin=1.1in]{geometry}
\usepackage{amsmath, amssymb, amsthm}
\usepackage{amscd}
\usepackage{microtype}
\usepackage{tikz}
\usetikzlibrary{arrows.meta}
\usepackage{flafter}
\usepackage[colorlinks,linkcolor=blue!55!black,citecolor=blue!55!black,urlcolor=blue!55!black]{hyperref}
\hypersetup{pdftitle={Weak Z2-stability of von Neumann algebras},pdfauthor={Matan Algrabli}}

\allowdisplaybreaks
\newtheorem{theorem}{Theorem}[section]
\newtheorem{proposition}[theorem]{Proposition}
\newtheorem{lemma}[theorem]{Lemma}
\newtheorem{corollary}[theorem]{Corollary}
\theoremstyle{definition}
\newtheorem{definition}[theorem]{Definition}
\newtheorem{example}[theorem]{Example}
\newtheorem{question}{Question}
\theoremstyle{remark}
\newtheorem{remark}[theorem]{Remark}

\newcommand{\C}{\mathbb{C}}
\newcommand{\R}{\mathbb{R}}
\newcommand{\T}{\mathbb{T}}
\newcommand{\Z}{\mathbb{Z}}
\newcommand{\cC}{\mathcal{C}}
\newcommand{\cA}{\mathcal{A}}
\newcommand{\cP}{\mathcal{P}}
\newcommand{\hA}{\widehat{\mathcal{A}}}
\newcommand{\hP}{\widehat{\mathcal{P}}}
\newcommand{\cV}{\mathcal{V}}
\newcommand{\uwto}{\xrightarrow{\mathrm{uw}}}
\newcommand{\vt}{\,\overline{\otimes}\,}
\DeclareMathOperator{\tr}{tr}
\DeclareMathOperator{\Tr}{Tr}
\DeclareMathOperator{\rank}{rank}
\DeclareMathOperator{\ran}{ran}
\DeclareMathOperator{\UCP}{UCP}
\DeclareMathOperator{\Log}{Log}
\renewcommand{\Re}{\operatorname{Re}}

\tikzset{
  conepic/.style={x={(1.75cm,-0.25cm)},y={(0.6cm,0.7cm)},z={(0cm,1.7cm)},
    font=\footnotesize,line join=round},
  outer/.style={blue!55!black},
  inner/.style={red!62!black},
}
\newcommand{\conepoints}{%
  \coordinate (O) at (0,0,0);
  \foreach \i/\ang in {1/90,2/210,3/330}{
    \coordinate (A\i) at ({cos(\ang)},{sin(\ang)},1);
    \coordinate (P\i) at ({0.42*cos(\ang)},{0.42*sin(\ang)},1);
    \coordinate (TA\i) at ({1.4*cos(\ang)},{1.4*sin(\ang)},1.4);
    \coordinate (TP\i) at ({0.588*cos(\ang)},{0.588*sin(\ang)},1.4);
  }%
}

\title{Weak \texorpdfstring{$\mathbb{Z}^2$}{Z2}-stability of von Neumann algebras}

\author{Matan Algrabli}
\address{RIMS, Kyoto University, Sakyo-ku, Kyoto 606-8502, Japan}
\email{matana@kurims.kyoto-u.ac.jp}


\date{\today}

\begin{document}

\begin{abstract}
We call a von Neumann algebra weakly $\mathbb{Z}^2$-stable if any two of its unitaries that commute approximately in the ultraweak topology are ultraweakly close to commuting unitaries in the algebra. This fails in general: there is a counterexample in $L^\infty[0,1]\,\overline{\otimes}\,M_3(\mathbb{C})$, and the obstruction is not a weighted winding number. We show that the ultraweak limits of pairs of commuting unitaries on a separable infinite-dimensional Hilbert space $H$ are exactly the compressions of pairs of commuting unitaries. Hence the counterexample persists when the commuting unitaries are allowed to lie in $B(H)$, and every counterexample in $B(H)$ has a joint cluster point with no unitary coordinate. By contrast, every $2\times2$ compression of a limit of approximately commuting unitaries is also a compression of commuting unitaries; the proof reduces this to the fact that positive partial transpose implies separability on $\mathbb{C}^3\otimes\mathbb{C}^2$. As a result, a von Neumann algebra with separable predual is weakly $\mathbb{Z}^2$-stable if and only if it is isomorphic to $\bigl(\bigoplus_iM_{n_i}(\mathbb{C})\bigr)\oplus L^\infty[0,1]$, where either summand may be absent; when the commuting unitaries may be taken in $B(H)$, a further summand $L^\infty[0,1]\,\overline{\otimes}\,M_2(\mathbb{C})$ is allowed.
\end{abstract}

\maketitle

\section{Introduction}\label{sec:intro}

Throughout, Hilbert spaces are separable and von Neumann algebras have separable predual. Let $M$ be a von Neumann algebra with predual $M_*$. The closed unit ball of $M$ is compact and metrizable in the ultraweak topology. Concretely, fix a dense sequence $(\varphi_j)_{j\ge1}$ in the unit ball of $M_*$ and put
\[
d(X,Y)=\sum_{j\ge1}2^{-j}\,|\varphi_j(X-Y)|.
\]
For bounded sequences, $d(X_k,Y_k)\to0$ if and only if $X_k-Y_k\to0$ ultraweakly; we write $X_k-Y_k\uwto0$. As usual, $[X,Y]=XY-YX$ and $\Re T=\frac12(T+T^*)$.

\begin{question}\label{q:main}
Given $\varepsilon>0$, does there exist $\delta>0$ such that for any two unitaries $U,V\in M$ with $d(UV,VU)<\delta$ there exist commuting unitaries $U',V'\in M$ with $d(U,U')+d(V,V')<\varepsilon$?
\end{question}

A pair of commuting unitaries is a unitary representation of $\Z^2$, which explains the following terminology.

\begin{definition}\label{def:relative-stability}
Let $M\subseteq N$ be a unital inclusion of von Neumann algebras, and let $U_k,V_k\in M$ be unitaries. \emph{Commuting approximants of $(U_k,V_k)$ in $N$} are unitaries $U_k',V_k'\in N$ such that $U_k'V_k'=V_k'U_k'$ for every $k$ and
\[
U_k-U_k'\uwto0,\qquad V_k-V_k'\uwto0.
\]
We say that $M$ is \emph{weakly $\Z^2$-stable relative to $N$} if commuting approximants in $N$ exist whenever $[U_k,V_k]\uwto0$, and \emph{weakly $\Z^2$-stable} if this holds with $N=M$.
\end{definition}

Negating the $\varepsilon$--$\delta$ statement shows that Question~\ref{q:main} has a positive answer for $M$ exactly when $M$ is weakly $\Z^2$-stable.

With the operator norm in place of $d$, the answer is negative for the direct sum $M=\bigoplus_nM_n(\C)$, by Voiculescu's example \cite{Voi83}, and the obstruction is a winding number \cite{EL89}. When the winding number vanishes, there are commuting unitary matrices $U',V'$ with $\|U-U'\|+\|V-V'\|\le C\|[U,V]\|^{2/15}$, where $C$ does not depend on the matrix size \cite[Thm.~1.2]{DHK}. For the tracial $2$-norm in place of $d$, Hadwin and Li obtained commuting approximants inside $C^*(U,V)$ \cite{HL}. In the ultraweak topology the answer for this algebra is positive, but in general it is negative, for a different reason, and it depends on the algebra in which the approximants are allowed to live.

Recall that an abelian von Neumann algebra is \emph{diffuse} if it has no minimal projections; a nonzero diffuse abelian von Neumann algebra is isomorphic to $L^\infty[0,1]$. Our main result settles the question.

\begin{theorem}\label{thm:classification}
Let $M\subseteq B(H)$ be a von Neumann algebra. Then $M$ is weakly $\Z^2$-stable relative to $B(H)$ if and only if
\[
M\cong\Big(\bigoplus_i M_{n_i}(\C)\Big)\oplus A_1\oplus M_2(A_2),
\]
where the $n_i$ are positive integers, $A_1$ and $A_2$ are diffuse abelian von Neumann algebras, and any of the three summands may be absent. Moreover, $M$ is weakly $\Z^2$-stable if and only if, in addition, the summand $M_2(A_2)$ is absent.
\end{theorem}

So the only obstruction is a copy of $L^\infty[0,1]\vt M_3(\C)$ in a corner of $M$, while a summand $L^\infty[0,1]\vt M_2(\C)$ obstructs approximation inside $M$ but not inside $B(H)$. The proof has three ingredients.

\emph{Limits of commuting unitaries.} Let $z,w$ be the coordinate functions on $\T^2$, and let $H$ be infinite-dimensional. A pair $(X,Y)$ in $B(H)$ is an ultraweak limit of pairs of commuting unitaries exactly when it is a compression of a pair of commuting unitaries, that is, $(X,Y)=(\Phi(z),\Phi(w))$ for a unital completely positive (UCP) map $\Phi:C(\T^2)\to B(H)$ (Proposition~\ref{prop:obstruction}). So weak $\Z^2$-stability relative to $B(H)$ asks whether every limit of approximately commuting unitaries is such a compression. For unitary matrices that almost commute in the operator norm, this is the case up to a small error \cite{Oza}.

\emph{A $3\times3$ obstruction.} The clock and shift matrices, multiplied by a rapidly oscillating phase, commute approximately in $L^\infty[0,1]\vt M_3(\C)$, and their limit is not a compression of commuting unitaries (Sections~\ref{sec:counterexample} and~\ref{sec:obstruction}).

\emph{No $2\times2$ obstruction.} A limit of approximately commuting unitaries satisfies two positivity conditions, labelled \eqref{star} below. For $2\times2$ matrices these conditions force a compression of commuting unitaries (Theorem~\ref{thm:main}). The proof, outlined at the beginning of Section~\ref{sec:level-two}, reduces this to Woronowicz's theorem that positive partial transpose implies separability on $\C^3\otimes\C^2$ \cite{Wor}.

We also show that in $B(H)$ every counterexample has a joint cluster point with no unitary coordinate, so that Voiculescu's unitaries cause no ultraweak obstruction (Section~\ref{sec:unitary-cluster-points}), and we separate the two notions of stability on an explicit sequence in $L^\infty[0,1]\vt M_2(\C)$ (Section~\ref{sec:relative-stability}).

\section{A counterexample}\label{sec:counterexample}

Throughout the paper, $\omega=e^{2\pi i/3}$,
\[
C=\begin{pmatrix}1&0&0\\0&\omega&0\\0&0&\omega^2\end{pmatrix},\qquad
S=\begin{pmatrix}0&0&1\\1&0&0\\0&1&0\end{pmatrix},\qquad
\kappa=\frac{1+\sqrt3}{2}.
\]
The clock matrix $C$ and the shift matrix $S$ are unitaries with $CS=\omega SC$. Note that $\kappa<\sqrt2$.

The idea is as follows. In Proposition~\ref{prop:counterexample} we use unitaries $\gamma_k\in L^\infty[0,1]$ with $\gamma_k\uwto1/\sqrt2$ and $\gamma_k^2\uwto0$. The pairs $(\gamma_k\otimes C,\gamma_k\otimes S)$ then converge ultraweakly to $(C/\sqrt2,S/\sqrt2)$, while both products $\gamma_k^2\otimes CS$ and $\gamma_k^2\otimes SC$ tend to $0$. For commuting unitary matrices $P,Q$, Lemma~\ref{lem:clock-shift} gives $\Re\tr(C^*P+S^*Q)\le\kappa$, where $\tr$ is the normalized trace, whereas this quantity equals $\sqrt2>\kappa$ at $(C/\sqrt2,S/\sqrt2)$, continuity of the functional then contradicts existence of commuting approximants.

\begin{lemma}\label{lem:clock-shift}
For all $\alpha,\beta\in\T$,
\[
\Re(\alpha C^*+\beta S^*)\le\kappa I.
\]
\end{lemma}

\begin{proof}
Write $\bar\alpha=e^{i\theta}$ and $\bar\beta=e^{i\phi}$. The matrix $\Re(\alpha C^*+\beta S^*)=\Re(e^{i\theta}C+e^{i\phi}S)$ has diagonal entries $\cos(\theta+2\pi j/3)$, $j=0,1,2$, and its other entries are $\frac12e^{\pm i\phi}$. Expanding the determinant, its characteristic polynomial $p$ satisfies
\[
p(\lambda)=\lambda^3-\frac32\lambda-\frac{\cos3\theta+\cos3\phi}{4}
\ge\lambda^3-\frac32\lambda-\frac12
=(\lambda+1)\Bigl(\lambda^2-\lambda-\frac12\Bigr).
\]
The right side is positive for $\lambda>\kappa$, the larger root of $\lambda^2-\lambda-\frac12$. So no eigenvalue exceeds $\kappa$.
\end{proof}

\begin{figure}[ht]
\centering
\begin{tikzpicture}[x=2.9cm,y=0.7cm,font=\footnotesize]
\foreach \n/\offset in {1/0,2/1.3,3/2.6}{
  \begin{scope}[shift={(\offset,0)}]
    \draw (0,0) -- (1,0);
    \draw (0,-1.2) -- (0,1.2);
    \node[left,inner sep=2pt] at (0,1) {$1$};
    \node[left,inner sep=2pt] at (0,-1) {$-1$};
    \node[right,inner sep=2pt] at (1,0) {$1$};
    \node[above] at (0.5,1.2) {$r_\n$};
    \pgfmathtruncatemacro{\N}{2^\n}
    \foreach \k in {1,...,\N}{
      \pgfmathsetmacro{\lo}{(\k-1)/\N}
      \pgfmathsetmacro{\hi}{\k/\N}
      \pgfmathtruncatemacro{\val}{isodd(\k) ? 1 : -1}
      \draw[thick] (\lo,\val) -- (\hi,\val);
      \draw[fill=white] (\lo,\val) circle (0.9pt);
      \draw[fill=white] (\hi,\val) circle (0.9pt);
    }
    \foreach \k in {0,...,\N}{
      \fill (\k/\N,0) circle (0.9pt);
    }
  \end{scope}
}
\end{tikzpicture}
\caption{The Rademacher functions $r_1$, $r_2$, $r_3$ on $[0,1]$.}
\label{fig:rademacher}
\end{figure}
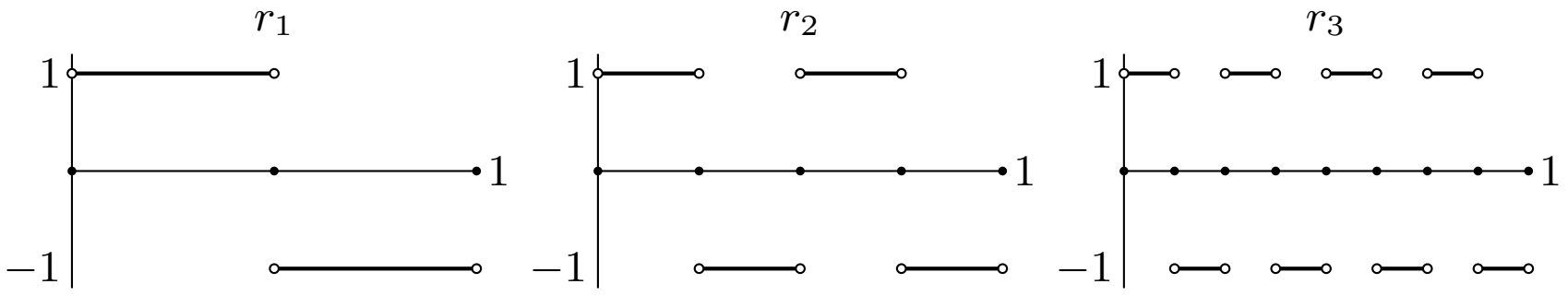

Multiplication is not jointly ultraweakly continuous, and all our examples come from this. The Rademacher functions
\[
r_k(t)=\operatorname{sgn}\bigl(\sin(2^k\pi t)\bigr),\qquad t\in[0,1],
\]
shown in Figure~\ref{fig:rademacher}, satisfy $r_k^2=1$ almost everywhere, and $r_k\uwto0$ in $L^\infty[0,1]$: for $k>m$ the integral of $r_k$ over a dyadic interval of length $2^{-m}$ is $0$, and the indicator functions of such intervals span a dense subspace of $L^1[0,1]$.

\begin{proposition}\label{prop:counterexample}
Let $M=L^\infty[0,1]\vt M_3(\C)$ and
\[
\gamma_k=\frac{1+ir_k}{\sqrt2},\qquad U_k=\gamma_k\otimes C,\qquad V_k=\gamma_k\otimes S.
\]
Then $U_k,V_k$ are unitaries in $M$ with $[U_k,V_k]\uwto0$, and they have no commuting approximants in $M$. In particular, $M$ is not weakly $\Z^2$-stable.
\end{proposition}

\begin{proof}
Since $|\gamma_k|=1$ and $\gamma_k^2=ir_k$, the operators $U_k,V_k$ are unitary, and $U_kV_k=ir_k\otimes CS$ and $V_kU_k=ir_k\otimes SC$ both tend to $0$ ultraweakly.

Let $\tau$ be the trace on $M$ given by integrating over $[0,1]$ the normalized trace $\tr$ of $M_3(\C)$, and consider the ultraweakly continuous real-linear functional
\[
F(P,Q)=\Re\tau(C^*P+S^*Q).
\]
Then $F(U_k,V_k)=2\Re\int_0^1\gamma_k(t)\,dt=\sqrt2$. Now let $P,Q\in M$ be commuting unitaries. For almost every $t$, the matrices $P(t),Q(t)$ are commuting unitaries, so they have an orthonormal basis $\xi_1,\xi_2,\xi_3$ of common eigenvectors, with eigenvalues $\alpha_j$ and $\beta_j$. By Lemma~\ref{lem:clock-shift},
\[
\Re\tr\bigl(C^*P(t)+S^*Q(t)\bigr)
=\frac13\sum_{j=1}^3\bigl\langle\Re(\alpha_jC^*+\beta_jS^*)\xi_j,\xi_j\bigr\rangle\le\kappa.
\]
Integrating, $F(P,Q)\le\kappa<\sqrt2$. If $U_k',V_k'$ were commuting approximants in $M$, then $F(U_k,V_k)-F(U_k',V_k')\to0$, which is impossible.
\end{proof}

In the tracial $2$-norm $\|T\|_2=\tau(T^*T)^{1/2}$, by contrast, $[U_k,V_k]=ir_k\otimes(\omega-1)SC$ has norm $|\omega-1|=\sqrt3$ for every $k$, so these pairs do not commute approximately in the sense of \cite{HL}.

\subsection{The Weyl relations}\label{sec:weyl}

The failure in Proposition~\ref{prop:counterexample} is not caused by the relation $CS=\omega SC$ as such. Let $H=L^2(\R)$ and, for $a,s\in\R$,
\[
(U_af)(x)=f(x+a),\qquad (V_sf)(x)=e^{isx}f(x),
\]
so that $U_aV_s=e^{ias}V_sU_a$. For fixed $a$, the Riemann--Lebesgue lemma gives $V_s\uwto0$ as $s\to\infty$, hence $[U_a,V_s]\uwto0$. These pairs do have commuting approximants in $B(H)$: let $m_s\in\Z$ be nearest to $as/(2\pi)$ and $a_s=2\pi m_s/s$. Then
\[
U_{a_s}V_s=V_sU_{a_s},\qquad|a_s-a|\le\frac\pi s,
\]
and $U_{a_s}-U_a\to0$ strongly, because translations are strongly continuous. In particular, this applies along the sequence $s_j=2\pi(j+\frac13)/a$ with $a>0$, for which $U_aV_{s_j}=\omega V_{s_j}U_a$.

\begin{remark}[A weighted winding number]\label{rem:winding}
In the norm setting, the obstruction for almost commuting unitary matrices is a winding number \cite{EL89}. A natural ultraweak analogue weights it by a density operator $\rho$: for unitaries $U,V$ with $\|UV-VU\|<2$, set
\[
w_\rho(U,V)=\frac{1}{2\pi i}\Tr\bigl[\rho\Log(UVU^*V^*)\bigr],
\]
with the principal branch of the logarithm; this makes sense because $\|UVU^*V^*-1\|=\|UV-VU\|<2$. Its nonvanishing is not the obstruction. In Proposition~\ref{prop:counterexample}, $U_kV_kU_k^*V_k^*=\omega I$, so $w_\rho(U_k,V_k)=\frac13$ for all $\rho$ and $k$. For the Weyl pairs, $U_aV_sU_a^*V_s^*=e^{ias}I$, so $w_\rho(U_a,V_s)=\theta/(2\pi)$ whenever $e^{ias}=e^{i\theta}$ with $\theta\in(-\pi,\pi)$. This takes nonzero values along $s\to\infty$, yet commuting approximants exist.
\end{remark}

So what is the obstruction in Proposition~\ref{prop:counterexample}? The next section answers this, and shows that it persists when the approximants are allowed in $B(H)$.

\section{Limits of commuting unitaries}\label{sec:obstruction}

Recall that $z,w$ are the coordinate functions on $\T^2$. For commuting unitaries $U,V$ we write $f\mapsto f(U,V)$ for the unital $*$-homomorphism of $C(\T^2)$ that sends $z,w$ to $U,V$. For a Hilbert space $H$ let
\[
\cC(H)=\bigl\{(\Phi(z),\Phi(w)):\Phi\in\UCP(C(\T^2),B(H))\bigr\},\qquad\cC_n=\cC(\C^n).
\]
By Stinespring's theorem \cite[Ch.~4]{Pau}, $(X,Y)\in\cC(H)$ if and only if $X=W^*\widehat UW$ and $Y=W^*\widehat VW$ for an isometry $W:H\to K$ and commuting unitaries $\widehat U,\widehat V$ on a Hilbert space $K$; we then say that $(X,Y)$ is a \emph{compression} of $(\widehat U,\widehat V)$.

\begin{proposition}\label{prop:obstruction}
Let $H$ be infinite-dimensional and $X,Y\in B(H)$. Then there are commuting unitaries $U_k,V_k\in B(H)$ with $U_k\uwto X$ and $V_k\uwto Y$ if and only if $(X,Y)\in\cC(H)$.
\end{proposition}

The ``if'' direction also follows from Arveson's theorem on isometric compressions \cite[Thm.~4]{Arv77}; we include a direct proof.

\begin{proof}
Let $U_k,V_k$ be commuting unitaries with $U_k\uwto X$ and $V_k\uwto Y$, and let $\pi_k(f)=f(U_k,V_k)$. Since $\|\pi_k(f)\|\le\|f\|_\infty$, each $\pi_k$ is a point of the product
\[
\prod_{f\in C(\T^2)}\{T\in B(H):\|T\|\le\|f\|_\infty\}
\]
of ultraweakly compact balls, which is compact by Tychonoff's theorem, so some subnet $(\pi_{k_\lambda})_\lambda$ converges in it, and we define
\[
\Phi(f)=\mathop{\mathrm{uw}\text{-}\lim}_{\lambda}\pi_{k_\lambda}(f)\qquad(f\in C(\T^2)).
\]
The map $\Phi$ is linear and unital, with $\Phi(z)=X$ and $\Phi(w)=Y$. It is completely positive: if $[f_{il}]\in M_r(C(\T^2))$ is positive and $\xi_1,\dots,\xi_r\in H$, then
\[
\sum_{i,l}\langle\Phi(f_{il})\xi_l,\xi_i\rangle
=\lim_\lambda\sum_{i,l}\langle\pi_{k_\lambda}(f_{il})\xi_l,\xi_i\rangle\ge0.
\]

Conversely, let $X=W^*\widehat UW$ and $Y=W^*\widehat VW$ as above, where $K$ may be taken separable. Choose an orthonormal basis $(e_j)_{j\ge1}$ of $H$. For each $k$, extend $e_j\mapsto We_j$ ($j\le k$) to a unitary $W_k:H\to K$; this is possible because both orthogonal complements are separable and infinite-dimensional. Then $W_k\to W$ strongly, and
\[
U_k=W_k^*\widehat UW_k,\qquad V_k=W_k^*\widehat VW_k
\]
are commuting unitaries on $H$ with
\[
\langle U_k\xi,\eta\rangle=\langle\widehat UW_k\xi,W_k\eta\rangle
\longrightarrow\langle\widehat UW\xi,W\eta\rangle=\langle X\xi,\eta\rangle\qquad(\xi,\eta\in H),
\]
and similarly for $V_k$. On bounded sets, weak operator and ultraweak convergence agree.
\end{proof}

A pair $(X,Y)$ is a \emph{joint cluster point} of $(U_k,V_k)$ if some subsequence has $U_{k_j}\uwto X$ and $V_{k_j}\uwto Y$.

\begin{corollary}\label{cor:cluster-points}
Let $H$ be infinite-dimensional and let $U_k,V_k\in B(H)$ be unitaries. Then $(U_k,V_k)$ has commuting approximants in $B(H)$ if and only if every joint cluster point of $(U_k,V_k)$ lies in $\cC(H)$.
\end{corollary}

\begin{proof}
If $U_k',V_k'$ are commuting approximants and $(X,Y)$ is the limit of $(U_{k_j},V_{k_j})$, then it is also the limit of $(U_{k_j}',V_{k_j}')$, so $(X,Y)\in\cC(H)$ by Proposition~\ref{prop:obstruction}.

Conversely, let $d$ be the metric of Section~\ref{sec:intro} for $B(H)$, and let $\delta_k$ be the infimum of $d(U_k,P)+d(V_k,Q)$ over all commuting unitaries $P,Q\in B(H)$. If $\delta_k\to0$, then any commuting unitaries $U_k',V_k'$ with $d(U_k,U_k')+d(V_k,V_k')<\delta_k+\frac1k$ are commuting approximants. Otherwise there are $\varepsilon>0$ and a subsequence with $\delta_{k_j}\ge\varepsilon$ for all $j$, and by compactness we may assume that $(U_{k_j},V_{k_j})$ converges to some $(X,Y)$. Then
\[
d(X,P)+d(Y,Q)=\lim_{j\to\infty}\bigl(d(U_{k_j},P)+d(V_{k_j},Q)\bigr)\ge\varepsilon
\]
for all commuting unitaries $P,Q\in B(H)$, so the joint cluster point $(X,Y)$ is not a limit of commuting unitaries, and $(X,Y)\notin\cC(H)$ by Proposition~\ref{prop:obstruction}.
\end{proof}

\begin{lemma}\label{lem:ucp-clock-shift}
Every $(X,Y)\in\cC_3$ satisfies
\[
\Re\tr(C^*X+S^*Y)\le\kappa<\sqrt2,
\]
where $\tr$ is the normalized trace. In particular, $(C/\sqrt2,S/\sqrt2)\notin\cC_3$.
\end{lemma}

\begin{proof}
Let $\Phi\in\UCP(C(\T^2),M_3(\C))$ with $\Phi(z)=X$ and $\Phi(w)=Y$. Then $\Phi(f)=\int f\,dF$ for a positive $M_3(\C)$-valued Borel measure $F$ on $\T^2$ with $F(\T^2)=I$ \cite[Ch.~4]{Pau}. Hence
\[
\kappa-\Re\tr(C^*X+S^*Y)=\int_{\T^2}\tr\bigl(h\,dF\bigr),
\]
where $h(z,w)=\kappa I-\Re(zC^*+wS^*)$ is a continuous function with positive matrix values, by Lemma~\ref{lem:clock-shift}. The integral is a limit of sums $\sum_j\tr\bigl(h(p_j)F(B_j)\bigr)$ over partitions $(B_j)$ of $\T^2$ with $p_j\in B_j$, and each term is the trace of a product of two positive matrices. So the integral is nonnegative. At $(C/\sqrt2,S/\sqrt2)$ the left side of the lemma equals $\sqrt2$.
\end{proof}

Gerhold and Shalit computed the exact threshold: $(tC,tS)\in\cC_3$ for $t\ge0$ if and only if $t\le\kappa/2$ \cite[Ex.~7.2]{GS}. Next we show that  the pairs of Proposition~\ref{prop:counterexample} have no commuting approximants even in $B(L^2[0,1]\otimes\C^3)$.
\begin{corollary}\label{cor:m3-corner}
Let $M\subseteq B(H)$ be a von Neumann algebra, $e\in M$ a nonzero projection and $A$ a diffuse abelian von Neumann algebra, and suppose that $eMe$ contains $A\vt M_3(\C)$ as a von Neumann subalgebra with unit $e$. Then $M$ is not weakly $\Z^2$-stable relative to $B(H)$.
\end{corollary}

\begin{proof}
Since $A\cong L^\infty[0,1]$, there are self-adjoint unitaries $r_k\in A$ with $r_k\uwto0$. Put $\gamma_k=(1+ir_k)/\sqrt2$ and
\[
U_k=\gamma_k\otimes C+(1-e),\qquad V_k=\gamma_k\otimes S+(1-e).
\]
As in Proposition~\ref{prop:counterexample}, these are unitaries in $M$ with $[U_k,V_k]=ir_k\otimes[C,S]\uwto0$, and
\[
U_k\uwto X=\tfrac1{\sqrt2}\,1\otimes C+(1-e),\qquad
V_k\uwto Y=\tfrac1{\sqrt2}\,1\otimes S+(1-e).
\]
The copy of $M_3(\C)$ in $eMe$ gives a decomposition $eH=K\otimes\C^3$ in which it acts as $1\otimes M_3(\C)$. Fix a unit vector $h\in K$ and let $J:\C^3\to H$ be the isometry $J\eta=h\otimes\eta$. Then $J^*XJ=C/\sqrt2$ and $J^*YJ=S/\sqrt2$. If $(X,Y)$ were in $\cC(H)$, then $(C/\sqrt2,S/\sqrt2)$ would be in $\cC_3$, contradicting Lemma~\ref{lem:ucp-clock-shift}. So $(X,Y)\notin\cC(H)$, and Corollary~\ref{cor:cluster-points} applies; $H$ is infinite-dimensional because $A$ is diffuse.
\end{proof}

This identifies the obstruction: the limit of the pairs $(U_k,V_k)$, compressed to $\C^3$, is not a compression of commuting unitaries. Note that the unitaries $U_k=\gamma_k\otimes C$ of Proposition~\ref{prop:counterexample} commute with one another, so approximation can fail even when all the $U_k$ lie in a fixed abelian von Neumann algebra.

\section{Unitary cluster points}\label{sec:unitary-cluster-points}

Neither coordinate of the limit $(C/\sqrt2,S/\sqrt2)$ is unitary. In $B(H)$ this is necessary for a counterexample. In this section $H$ is infinite-dimensional.

\begin{proposition}\label{prop:unitary-cluster-point}
Let $U_k,V_k\in B(H)$ be unitaries with $[U_k,V_k]\uwto0$. If every joint cluster point $(X,Y)$ of $(U_k,V_k)$ has a unitary coordinate, then $(U_k,V_k)$ has commuting approximants in $B(H)$.
\end{proposition}

\begin{proof}
By Corollary~\ref{cor:cluster-points}, we must show that every joint cluster point $(X,Y)$ lies in $\cC(H)$. Exchanging $z$ and $w$, we may assume that $X$ is unitary. Let $U_{k_j}\uwto X$ and $V_{k_j}\uwto Y$.

First, $U_{k_j}\to X$ strongly: for $\xi\in H$,
\[
\|(U_{k_j}-X)\xi\|^2=2\|\xi\|^2-2\Re\langle U_{k_j}\xi,X\xi\rangle\longrightarrow2\|\xi\|^2-2\|X\xi\|^2=0.
\]
In the same way, $U_{k_j}^*\to X^*$ strongly.

Next, $[X,Y]=0$. For $\xi,\eta\in H$,
\begin{align*}
\langle U_{k_j}V_{k_j}\xi,\eta\rangle&=\langle V_{k_j}\xi,U_{k_j}^*\eta\rangle\longrightarrow\langle XY\xi,\eta\rangle,\\
\langle V_{k_j}U_{k_j}\xi,\eta\rangle&\longrightarrow\langle YX\xi,\eta\rangle,
\end{align*}
because $U_{k_j}^*\eta\to X^*\eta$ and $U_{k_j}\xi\to X\xi$ in norm. As the commutators tend to $0$ ultraweakly, $[X,Y]=0$.

Finally, we dilate. Since $X$ is unitary and commutes with the contraction $Y$, it also commutes with $Y^*$, hence with $D=(I-Y^*Y)^{1/2}$ and $D_*=(I-YY^*)^{1/2}$. On $H\oplus H$, the operators
\[
\widehat X=\begin{pmatrix}X&0\\0&X\end{pmatrix},\qquad
\widehat Y=\begin{pmatrix}Y&D_*\\D&-Y^*\end{pmatrix}
\]
are therefore commuting unitaries ($\widehat Y$ is the Halmos dilation of $Y$). With the isometry $J\xi=(\xi,0)$ we get $J^*\widehat XJ=X$ and $J^*\widehat YJ=Y$, so $(X,Y)\in\cC(H)$.
\end{proof}

\begin{example}[Voiculescu's unitaries]\label{ex:voiculescu-uw}
Let $(e_j)_{j\ge1}$ be an orthonormal basis of $H$, let $P_n$ be the projection onto $\operatorname{span}\{e_1,\ldots,e_n\}$, and let $\omega_n=e^{2\pi i/n}$. Let $C_n,S_n\in B(H)$ be the unitaries that act on $P_nH$ as the $n\times n$ clock and shift,
\[
C_ne_j=\omega_n^{\,j-1}e_j,\qquad S_ne_j=e_{j+1}\ (j<n),\quad S_ne_n=e_1,
\]
and as the identity on $(I-P_n)H$. Then $\|[C_n,S_n]\|=|\omega_n-1|\to0$, and Voiculescu showed that on $P_nH$ the pair $(C_n,S_n)$ is not norm-close to any commuting pair of unitary matrices \cite{Voi83}.

In the ultraweak topology there is no obstruction: $C_ne_j\to e_j$ for each fixed $j$, so $C_n\to I$ strongly, and Proposition~\ref{prop:unitary-cluster-point} applies. Here the approximants are explicit: $U_n'=I$ and $V_n'=S_n$. They are poor approximants in norm, since $\|C_n-I\|\to2$.

Accordingly, the weighted winding number of Remark~\ref{rem:winding} vanishes in the limit. For $n\ge3$, $C_nS_nC_n^*S_n^*=\omega_nP_n+(I-P_n)$, so
\[
w_\rho(C_n,S_n)=\frac{\Tr(\rho P_n)}{n}\longrightarrow0
\]
for every density operator $\rho$, whereas the unweighted trace over $P_nH$ gives the integer winding number $1$ that obstructs norm approximation \cite{EL89}.
\end{example}

\section{Dependence on the ambient algebra}\label{sec:relative-stability}

\enlargethispage{\baselineskip}%
For $2\times2$ matrices, weak $\Z^2$-stability and weak $\Z^2$-stability relative to $B(H)$ separate on a single sequence. Let
\[
X_0=\begin{pmatrix}1&0\\0&0\end{pmatrix},\qquad
Y_0=\frac1{\sqrt2}\begin{pmatrix}0&1\\1&0\end{pmatrix}.
\]

\begin{proposition}\label{prop:m2-relative}
Let $M=L^\infty[0,1]\vt M_2(\C)$, acting on $H=L^2[0,1]\otimes\C^2$, and set
\[
U_k=\begin{pmatrix}1&0\\0&ir_k\end{pmatrix},\qquad
V_k=\frac{1-ir_k}{\sqrt2}\begin{pmatrix}0&1\\1&0\end{pmatrix}.
\]
\begin{enumerate}
  \item $U_k,V_k$ are unitaries in $M$ with $[U_k,V_k]\uwto0$, $U_k\uwto1\otimes X_0$ and $V_k\uwto1\otimes Y_0$.
  \item $(U_k,V_k)$ has no commuting approximants in $M$. In particular, $M$ is not weakly $\Z^2$-stable.
  \item $(U_k,V_k)$ has commuting approximants in $B(H)$.
\end{enumerate}
\end{proposition}

\begin{proof}
(1) Since $r_k=\pm1$, both operators are unitary, and
\[
[U_k,V_k]=\frac{(1-ir_k)^2}{\sqrt2}\begin{pmatrix}0&1\\-1&0\end{pmatrix}
=-i\sqrt2\,r_k\begin{pmatrix}0&1\\-1&0\end{pmatrix}\uwto0.
\]
The limits of $U_k$ and $V_k$ follow from $r_k\uwto0$.

(2) Let $K\subseteq M_2(\C)^2$ be the set of commuting pairs of unitaries. It is compact, so its convex hull $\operatorname{conv}K$ is compact. Suppose $U_k',V_k'\in M$ are commuting approximants, and let $\int$ denote entrywise integration over $[0,1]$. For almost every $t$ the pair $(U_k'(t),V_k'(t))$ lies in $K$, so the average $(\int U_k',\int V_k')$ lies in the closed convex set $\operatorname{conv}K$, by the Hahn--Banach separation theorem. These averages converge to $(X_0,Y_0)$, because $U_k'\uwto1\otimes X_0$ and $V_k'\uwto1\otimes Y_0$. Hence $(X_0,Y_0)\in\operatorname{conv}K$, that is,
\[
(X_0,Y_0)=\sum_jt_j(P_j,Q_j),\qquad t_j>0,\quad\sum_jt_j=1,\quad(P_j,Q_j)\in K.
\]
This is impossible. Since $\sum_jt_j(P_j)_{11}=(X_0)_{11}=1$ and $|(P_j)_{11}|\le1$, every $(P_j)_{11}$ equals $1$; as $P_j$ is unitary, $P_j=\operatorname{diag}(1,\lambda_j)$ with $|\lambda_j|=1$. Comparing the $(1,2)$ entries of $P_jQ_j=Q_jP_j$ gives $(Q_j)_{12}=\lambda_j(Q_j)_{12}$, so $(Q_j)_{12}=0$ unless $\lambda_j=1$. Let $p$ be the sum of the $t_j$ with $\lambda_j=1$. Then
\[
\frac1{\sqrt2}=(Y_0)_{12}=\sum_{\lambda_j=1}t_j(Q_j)_{12},\qquad
0=(X_0)_{22}=p+\sum_{\lambda_j\ne1}t_j\lambda_j.
\]
The first sum has modulus at most $p$, because $|(Q_j)_{12}|\le1$, and the second has modulus at most $1-p$. Hence $p\ge\frac1{\sqrt2}$ and $p\le1-p$, which is impossible.

(3) The only joint cluster point is $(1\otimes X_0,1\otimes Y_0)$. If $\Psi\in\UCP(C(\T^2),M_2(\C))$ has $\Psi(z)=X_0$ and $\Psi(w)=Y_0$, then $f\mapsto1\otimes\Psi(f)$ shows that this cluster point lies in $\cC(H)$. So by Corollary~\ref{cor:cluster-points} it suffices to show $(X_0,Y_0)\in\cC_2$. Consider the four positive matrices
\[
F_{(1,\pm1)}=\begin{pmatrix}\frac12&\pm\frac1{2\sqrt2}\\[2pt]\pm\frac1{2\sqrt2}&\frac14\end{pmatrix},\qquad
F_{(-1,\pm1)}=\begin{pmatrix}0&0\\0&\frac14\end{pmatrix},
\]
indexed by four points $p=(z,w)$ of $\T^2$. They sum to $I$, and a direct computation gives $\sum_pzF_p=X_0$ and $\sum_pwF_p=Y_0$, hence $f\mapsto \sum_pf(p)F_p$ is the desired $\UCP$ map from $C(\T^2)$.
\end{proof}

\begin{remark}\label{rem:m2-relative}
The proof of (2) shows that $(X_0,Y_0)$ is not a convex combination of commuting pairs of $2\times2$ unitaries, although by (3) it is a compression of commuting unitaries: inside $M$, commuting approximants can only average commuting pairs pointwise. The matrices $F_p$ in (3) are positive and sum to $I$, that is, they form a POVM, so $f\mapsto\sum_pf(p)F_p$ is UCP (Lemma~\ref{lem:masses}). The main point of the rest of the paper is that such a POVM exists for every limit of approximately commuting unitaries, compressed to $\C^2$ (Theorem~\ref{thm:main}). 
\end{remark}

\section{Limits of approximately commuting unitaries}\label{sec:matrix-ranges}

By Proposition~\ref{prop:obstruction}, the limits of commuting unitaries, compressed to $\C^n$, form the set $\cC_n$; it is the \emph{matrix range} of the pair $(z,w)$ at level $n$ in the sense of Arveson \cite{Arv72}. Compressed in the same way, the limits of \emph{approximately} commuting unitaries form a set $\cA_n\supseteq\cC_n$ defined by a positivity condition, and slicing by normal states reduces the stability of $M_n(A)$ relative to $B(H)$ to the equality $\cA_n=\cC_n$.

For unitaries $U,V$ in a $C^*$-algebra, the rows $(1\ \,U\ \,UV)$ and $(1\ \,V\ \,VU)$ have the positive Gram matrices
\begin{equation}\label{eq:gram}
\begin{pmatrix}1&U&UV\\U^*&1&V\\(UV)^*&V^*&1\end{pmatrix},\qquad
\begin{pmatrix}1&V&VU\\V^*&1&U\\(VU)^*&U^*&1\end{pmatrix}.
\end{equation}
In a limit of approximately commuting unitaries, $U$ and $V$ become some operators $X$ and $Y$, and, along a subsequence, the products $UV$ and $VU$ become one and the same operator $Z$.

\begin{definition}\label{def:An}
Let $\cA_n$ be the set of pairs $(X,Y)\in M_n(\C)^2$ for which some $Z\in M_n(\C)$ satisfies
\begin{equation*}\tag{$\star$}\label{star}
\begin{pmatrix}I&X&Z\\X^*&I&Y\\Z^*&Y^*&I\end{pmatrix}\ge0,\qquad
\begin{pmatrix}I&Y&Z\\Y^*&I&X\\Z^*&X^*&I\end{pmatrix}\ge0.
\end{equation*}
\end{definition}

The inequalities \eqref{star} appear as necessary conditions for extending operator-valued positive definite functions on $\Z^2$ \cite{BT}.

\subsection{The square}\label{sec:square}

In this subsection all blocks are $n\times n$ matrices. A positive block matrix $G=[G_{ij}]$ is a \emph{Gram matrix}: $G=E^*E$ for a row $E=[E_i]$ of linear maps into some $\C^m$, and then $\rank G=\dim\ran E$. Two rows $[E_i]$ and $[E_i']$ with the same Gram matrix differ by a unitary $W$ on $\C^m$, that is, $WE_i'=E_i$, because $\sum_iE_i'\xi_i\mapsto\sum_iE_i\xi_i$ is a well-defined isometry.

\begin{figure}[ht]
\centering
\begin{tikzpicture}[scale=0.88,font=\footnotesize,
  gv/.style={circle,draw,thick,fill=white,inner sep=1pt,minimum size=4.6mm},
  >={Latex[length=1.6mm]}]
 \fill[blue!10] (0,2.1)--(2.7,2.1)--(2.7,0)--cycle;
 \fill[red!10] (0,2.1)--(0,0)--(2.7,0)--cycle;
 \node[gv] (v0) at (0,2.1) {$0$};
 \node[gv] (v1) at (2.7,2.1) {$1$};
 \node[gv] (v2) at (0,0) {$2$};
 \node[gv] (v3) at (2.7,0) {$3$};
 \draw[->,thick] (v0)--node[above]{$X$}(v1);
 \draw[->,thick] (v2)--node[below]{$X$}(v3);
 \draw[->,thick] (v0)--node[left]{$Y$}(v2);
 \draw[->,thick] (v1)--node[right]{$Y$}(v3);
 \draw[->] (v0)--node[pos=.22,below left,inner sep=1pt]{$Z$}(v3);
 \draw[->,dashed] (v1)--node[pos=.22,below right,inner sep=1pt]{$Z'$}(v2);
 \node[blue!60!black] at (1.35,1.72) {$013$};
 \node[red!60!black] at (1.35,0.38) {$023$};
\end{tikzpicture}
\caption{The square $G$: the arrow $i\to j$ carries the block $G_{ij}$, each vertex carries $D$, and the shaded triangles are $G[013]$ and $G[023]$.}
\label{fig:square}
\end{figure}
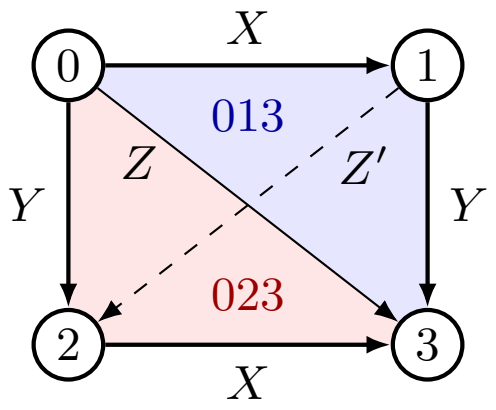

For $D\ge0$ and $X,Y,Z,Z'$ let
\begin{equation}\label{eq:G}
G=\begin{pmatrix}
D&X&Y&Z\\
X^*&D&Z'&Y\\
Y^*&Z'^*&D&X\\
Z^*&Y^*&X^*&D
\end{pmatrix},
\end{equation}
with block indices $0,1,2,3$, and let $G[\sigma]$ be its principal submatrix on a set $\sigma$ of indices. We call a matrix of this form a \emph{square for $(D,X,Y)$}, and we picture the indices as the vertices of a square (Figure~\ref{fig:square}): the sides $01,23$ carry $X$, the sides $02,13$ carry $Y$, and the diagonals $03,12$ carry $Z,Z'$. The \emph{triangles} $G[013]$ and $G[023]$ do not involve $Z'$; for $D=I$ they are the two matrices in \eqref{star}.

\begin{lemma}[Gluing]\label{lem:glue}
If $G[013]\ge0$ and $G[023]\ge0$, then some $Z'$ gives $G\ge0$.
\end{lemma}

\begin{proof}
Write $G[013]=E^*E$ and $G[023]=E'^*E'$ with $E=[E_0\ E_1\ E_3]$ and $E'=[E_0'\ E_2'\ E_3']$, where all blocks map $\C^n\to\C^{3n}$. Both $[E_0\ E_3]$ and $[E_0'\ E_3']$ have the Gram matrix $\left(\begin{smallmatrix}D&Z\\Z^*&D\end{smallmatrix}\right)$, so there is a unitary $W$ with $WE_0'=E_0$ and $WE_3'=E_3$. The Gram matrix of $[E_0\ E_1\ WE_2'\ E_3]$ is the square $G$ with $Z'=E_1^*WE_2'$.
\end{proof}

\begin{lemma}[Dilation]\label{lem:dilation}
Let $G=E^*E\ge0$ be a square with $D=I$, where $E=[E_0\ E_1\ E_2\ E_3]$ and $E_i:\C^n\to\C^m$. Then the $E_i$ are isometries, and there are unitaries $U,V$ on $\C^m$ with
\[
UE_0=E_1,\quad UE_2=E_3,\qquad VE_0=E_2,\quad VE_1=E_3.
\]
In particular $X=E_0^*UE_0$, $Y=E_0^*VE_0$ and $UVE_0=VUE_0$.
\end{lemma}

\begin{proof}
$E_i^*E_i=D=I$. The pairs $(E_0,E_2)$ and $(E_1,E_3)$ have the same Gram matrix $\left(\begin{smallmatrix}I&Y\\Y^*&I\end{smallmatrix}\right)$, which gives $U$, and the pairs $(E_0,E_1)$ and $(E_2,E_3)$ have the same Gram matrix $\left(\begin{smallmatrix}I&X\\X^*&I\end{smallmatrix}\right)$, which gives $V$. Then $E_0^*UE_0=E_0^*E_1=X$, $E_0^*VE_0=E_0^*E_2=Y$ and $UVE_0=UE_2=E_3=VE_1=VUE_0$.
\end{proof}

\begin{proposition}\label{prop:meaning}
For $X,Y\in M_n(\C)$ the following are equivalent.
\begin{enumerate}
  \item $(X,Y)\in\cA_n$.
  \item $X=E_0^*UE_0$ and $Y=E_0^*VE_0$ for an isometry $E_0:\C^n\to\C^m$ and unitaries $U,V$ on $\C^m$ that commute \emph{on the range of $E_0$}, that is, $UVE_0=VUE_0$.
  \item $(X,Y)=(\theta(X'),\theta(Y'))$ for a normal UCP map $\theta:M\to M_n(\C)$ on a von Neumann algebra $M$ and unitaries $U_k,V_k\in M$ with $U_k\uwto X'$, $V_k\uwto Y'$ and $[U_k,V_k]\uwto0$.
\end{enumerate}
Moreover, $\cC_n\subseteq\cA_n$.
\end{proposition}

\begin{proof}
(1)$\Rightarrow$(2). By \eqref{star} and Lemma~\ref{lem:glue}, $(I,X,Y)$ has a square $G\ge0$, and Lemma~\ref{lem:dilation} gives (2).

(2)$\Rightarrow$(3). Apply the second half of the proof of Proposition~\ref{prop:obstruction} to the isometry $E_0\otimes1$ from $\C^n\otimes\ell^2$ to $\C^m\otimes\ell^2$ and the unitaries $U\otimes1$, $V\otimes1$. The resulting unitaries on $\C^n\otimes\ell^2$ converge ultraweakly to $X\otimes1$ and $Y\otimes1$, and their commutators tend to $0$ ultraweakly because $[U,V]E_0=0$. Let $\theta$ be the compression to $\C^n\otimes e$ for a unit vector $e\in\ell^2$.

(3)$\Rightarrow$(1). Apply $\theta$ entrywise to \eqref{eq:gram} for $U_k,V_k$. Along a subsequence $\theta(U_kV_k)\to Z$, and then also $\theta(V_kU_k)\to Z$, because $\theta([U_k,V_k])\to0$. The limits of the two positive matrices are \eqref{star} for $X$, $Y$ and $Z$. In the same way, applying $\Phi\in\UCP(C(\T^2),M_n(\C))$ to \eqref{eq:gram} for $U=z$, $V=w$ gives \eqref{star} for $\Phi(z)$, $\Phi(w)$ and $\Phi(zw)$, so $\cC_n\subseteq\cA_n$.
\end{proof}

\subsection{From matrices to \texorpdfstring{$M_n(A)$}{Mn(A)}}\label{sec:transfer}

\begin{proposition}\label{prop:matrix-range-relative-stability}
Let $A$ be an abelian von Neumann algebra and let $M_n(A)\subseteq B(H)$ be a unital inclusion of von Neumann algebras, with $H$ infinite-dimensional. If $\cA_n=\cC_n$, then $M_n(A)$ is weakly $\Z^2$-stable relative to $B(H)$.
\end{proposition}

\begin{proof}
Let $U_k,V_k\in M_n(A)$ be unitaries with $[U_k,V_k]\uwto0$, and let $(X,Y)$ be a joint cluster point; it lies in $M_n(A)$. By Corollary~\ref{cor:cluster-points} we must show $(X,Y)\in\cC(H)$.

For a normal state $\mu$ on $A$, the map $\theta_\mu=\mathrm{id}\otimes\mu:M_n(A)\to M_n(\C)$ is normal and UCP. By Proposition~\ref{prop:meaning}, applied to a subsequence converging to $(X,Y)$, and by the hypothesis, $(\theta_\mu(X),\theta_\mu(Y))\in\cA_n=\cC_n$, so some $\varphi_\mu\in\UCP(C(\T^2),M_n(\C))$ has $\varphi_\mu(z)=\theta_\mu(X)$ and $\varphi_\mu(w)=\theta_\mu(Y)$.

Since $1,z,\bar z,w,\bar w$ are linearly independent, there is a unique unital $*$-linear map
\[
\Psi:E=\operatorname{span}\{1,z,\bar z,w,\bar w\}\to M_n(A)
\]
with $\Psi(z)=X$ and $\Psi(w)=Y$.
For every $\mu$, the maps $\theta_\mu\circ\Psi$ and $\varphi_\mu|_E$ are unital, $*$-linear and agree on $z,w$, so they coincide: the left square of
\[
\begin{CD}
E@>{\Psi}>>M_n(A)\\
@VVV@VV{\theta_\mu}V\\
C(\T^2)@>{\varphi_\mu}>>M_n(\C)
\end{CD}
\qquad\qquad\qquad
\begin{CD}
E@>{\Psi}>>M_n(A)\\
@VVV@VVV\\
C(\T^2)@>{\Phi}>>B(H)
\end{CD}
\]
commutes (unlabelled arrows are inclusions), and $\theta_\mu\circ\Psi$ is completely positive. We claim that $\Psi$ is completely positive. 

Let $P=[P_{ij}]\in M_r(E)$ be positive; we must show that $Q=[\Psi(P_{ij})]\in M_{rn}(A)$ is positive. Write $A=L^\infty(\Omega,\nu)$, so that $Q$ is a bounded measurable function $\Omega\to M_{rn}(\C)$. If $\mu$ is the normal state with probability density $g$, then $\int Qg\,d\nu=(\mathrm{id}\otimes\mu)(Q)=[\theta_\mu\Psi(P_{ij})]\ge0$, because $\theta_\mu\circ\Psi$ is completely positive. So, for each $\xi\in\C^{rn}$, the function $\langle Q(t)\xi,\xi\rangle$ has nonnegative integral against every probability density, and is therefore nonnegative for almost every $t$. Letting $\xi$ run through a countable dense set gives $Q(t)\ge0$ almost everywhere, that is, $Q\ge0$.

By Arveson's extension theorem \cite{Arv}, $\Psi$ extends to a UCP map $\Phi:C(\T^2)\to B(H)$ (the right square), and $(X,Y)=(\Phi(z),\Phi(w))\in\cC(H)$.
\end{proof}

\begin{theorem}\label{thm:matrix-range-threshold}
$\cC_n=\cA_n$ for $n\le2$, and $\cC_n\subsetneq\cA_n$ for $n\ge3$.
\end{theorem}

\begin{proof}
By Proposition~\ref{prop:meaning}, $\cC_n\subseteq\cA_n$ for every $n$, and equality for $n=2$ is Theorem~\ref{thm:main} below. If $(x,y)\in\cA_1$, then $|x|,|y|\le1$ by the $2\times2$ principal minors of \eqref{star}, so $(x,y)\in\cC_1$ by Lemma~\ref{lem:masses}.

Let $n\ge3$ and put $X=\frac1{\sqrt2}C\oplus I_{n-3}$, $Y=\frac1{\sqrt2}S\oplus I_{n-3}$ and $Z=0\oplus I_{n-3}$. On the summand $\C^{n-3}$ both matrices in \eqref{star} are positive, and on $\C^3$ they are positive because their Schur complements $I-X^*X-YY^*$ and $I-Y^*Y-XX^*$ vanish. So $(X,Y)\in\cA_n$. If $(X,Y)$ were in $\cC_n$, compressing to $\C^3$ would give $(C/\sqrt2,S/\sqrt2)\in\cC_3$, contradicting Lemma~\ref{lem:ucp-clock-shift}.
\end{proof}

\begin{corollary}\label{cor:mn-relative}
Let $H=L^2[0,1]\otimes\C^n$. The von Neumann algebra $L^\infty[0,1]\vt M_n(\C)\subseteq B(H)$ is weakly $\Z^2$-stable relative to $B(H)$ if and only if $n\le2$.
\end{corollary}

\begin{proof}
For $n\le2$, combine Theorem~\ref{thm:matrix-range-threshold} with Proposition~\ref{prop:matrix-range-relative-stability}. For $n\ge3$, apply Corollary~\ref{cor:m3-corner} to the projection $e=1\otimes(I_3\oplus0)$.
\end{proof}

\section{Level two}\label{sec:level-two}

It remains to prove the case $n=2$ of Theorem~\ref{thm:matrix-range-threshold}, namely $\cA_2\subseteq\cC_2$. We show that every pair in $\cA_2$ arises as $(X_0,Y_0)$ did in the proof of Proposition~\ref{prop:m2-relative}: as an average of finitely many points of $\T^2$, weighted by positive matrices.

Positive matrices $F_1,\dots,F_m\in M_n(\C)$ with $\sum_jF_j=I$ form a \emph{POVM} (positive operator-valued measure); we think of $F_j$ as a mass placed at a point $(z_j,w_j)$. Let $\cP_n$ be the set of \emph{POVM averages} $\bigl(\sum_jz_jF_j,\sum_jw_jF_j\bigr)$ with $(z_j,w_j)\in\T^2$.

\begin{lemma}\label{lem:masses}
$\cP_n\subseteq\cC_n$. Moreover, masses $F_j\ge0$ at points $(z_j,w_j)$ of the closed bidisk can be replaced by masses at points of $\T^2$ without changing the sums $\sum_jF_j$, $\sum_jz_jF_j$ and $\sum_jw_jF_j$.
\end{lemma}

\begin{proof}
For $(z_j,w_j)\in\T^2$, the map $\Phi(f)=\sum_jf(z_j,w_j)F_j$ is UCP, because it is the compression of the $*$-homomorphism $f\mapsto\bigoplus_jf(z_j,w_j)I$ on $(\C^n)^m$ by the isometry $\xi\mapsto(F_j^{1/2}\xi)_j$. A point $z$ of the closed disk is the midpoint of two points $z_\pm\in\T$, so a mass $F$ at $(z,w)$ can be replaced by the four masses $\frac14F$ at $(z_s,w_t)$, $s,t=\pm$.
\end{proof}

In the rest of this section all blocks are $2\times2$ complex matrices.

\begin{theorem}\label{thm:main}
If $X,Y,Z\in M_2(\C)$ satisfy \eqref{star}, then $X$ and $Y$ are the averages of a POVM: there are finitely many positive matrices $F_j$ and points $(z_j,w_j)\in\T^2$ with
\begin{equation}\label{eq:measure}
\sum_jF_j=I,\qquad\sum_jz_jF_j=X,\qquad\sum_jw_jF_j=Y.
\end{equation}
That is, $\cA_2\subseteq\cP_2$; consequently $\cA_2=\cC_2=\cP_2$, by Lemma~\ref{lem:masses} and Proposition~\ref{prop:meaning}.
\end{theorem}

The proof is a chain of reductions, one in each subsection below. We reduce the theorem to an inclusion $\hA\subseteq\hP$ of convex cones (Section~\ref{sec:cones}), then to the triples $(I,X,Y)$ that span extreme rays of $\hA$ (Section~\ref{sec:extreme}), and then to the separability of every positive square for such a triple (Section~\ref{sec:separable}). Separability comes from Woronowicz's theorem \cite{Wor}: a positive matrix on $\C^3\otimes\C^2$ with positive partial transpose (PPT) is separable. Every positive square is PPT. Squares are matrices on $\C^4\otimes\C^2$, where the theorem fails in general but still holds for matrices of rank at most $4$ (Section~\ref{sec:ppt}). Finally, extremality forces the rank down to $4$ when $\|X\|<1$ and $\|Y\|<1$, and when $\|X\|=1$ or $\|Y\|=1$ a positive square is separable whatever its rank (Section~\ref{sec:points}).

\subsection{Two cones}\label{sec:cones}

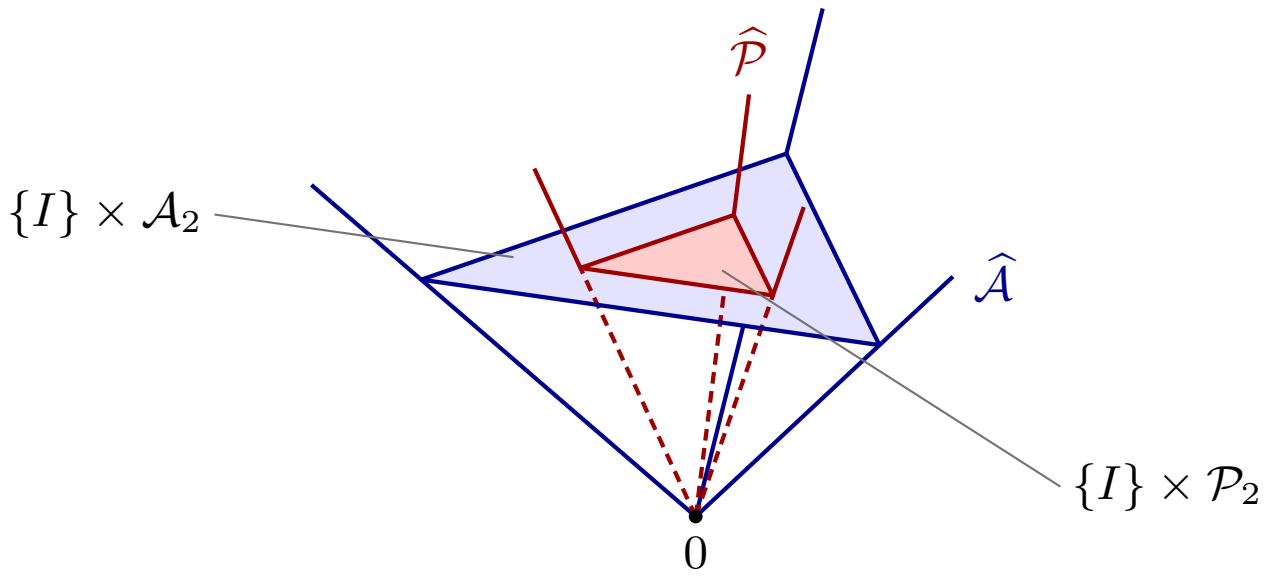
\begin{figure}[ht]
\centering
\begin{tikzpicture}[conepic]
 \conepoints
 \foreach \i in {1,2,3}{\draw[outer,thick] (O)--(A\i);}
 \fill[blue!11] (A1)--(A2)--(A3)--cycle;
 \foreach \i in {1,2,3}{\draw[inner,thick,dash pattern=on 2.2pt off 1.4pt] (O)--(P\i);}
 \draw[outer,thick] (A1)--(A2)--(A3)--cycle;
 \fill[red!20] (P1)--(P2)--(P3)--cycle;
 \draw[inner,thick] (P1)--(P2)--(P3)--cycle;
 \foreach \i in {1,2,3}{\draw[outer,thick] (A\i)--(TA\i);}
 \foreach \i in {1,2,3}{\draw[inner,thick] (P\i)--(TP\i);}
 \fill (O) circle (1.3pt) node[below] {$0$};
 \node[outer,right] at (TA3) {$\hA$};
 \node[inner,above] at (TP1) {$\hP$};
 \draw[black!55,thin] (-0.62,-0.2,1)--(-1.75,-0.2,1) node[anchor=east,black,inner sep=2pt] {$\{I\}\times\cA_2$};
 \draw[black!55,thin] (0.12,-0.06,1)--(1.55,-0.5,0.55) node[anchor=west,black,inner sep=2pt] {$\{I\}\times\cP_2$};
\end{tikzpicture}
\caption{The cones $\hP\subseteq\hA$ and their slices at $D=I$, drawn schematically in dimension $3$; the triples $(D,X,Y)$ with $D$ Hermitian form a real vector space of dimension $4+8+8=20$. Theorem~\ref{thm:main} says that the two slices coincide, and we prove that the two cones do.}
\label{fig:cones}
\end{figure}

Let $\hA$ be the set of triples $(D,X,Y)$ that have a square $G\ge0$, as in Section~\ref{sec:square}. A mass $F\ge0$ at a point $(z,w)\in\T^2$ has the positive square
\begin{equation}\label{eq:point-mass}
[c_i\bar c_jF]_{i,j}=cc^*\otimes F,\qquad c=(1,\bar z,\bar w,\bar z\bar w),
\end{equation}
which is a square for $(F,zF,wF)$. Let $\hP$ be the set of finite sums $\sum_j(F_j,z_jF_j,w_jF_j)$ of such triples. Positive squares can be added, so both are convex cones, and $\hP\subseteq\hA$. Their slices at $D=I$ are the two sets in Theorem~\ref{thm:main} (Figure~\ref{fig:cones}): the slice of $\hP$ is $\{I\}\times\cP_2$ by definition, and the slice of $\hA$ is $\{I\}\times\cA_2$ by Lemma~\ref{lem:glue}, since the triangles $G[013]$, $G[023]$ of a square with $D=I$ are the matrices in \eqref{star}. \emph{So it suffices to prove $\hA\subseteq\hP$.}

If $G\ge0$, the Cauchy--Schwarz inequality for a vector $\xi$ in the block $i$ and a vector $\eta$ in the block $j\ne i$ gives
\begin{equation}\label{eq:F1}
|\xi^*G_{ij}\eta|^2\le(\xi^*D\xi)(\eta^*D\eta),\quad\text{so }\|G_{ij}\|\le\|D\|.
\end{equation}

\subsection{Reduction to extreme rays}\label{sec:extreme}

A point $q\ne0$ of a convex cone \emph{spans an extreme ray} if $q=q_1+q_2$ with $q_1,q_2$ in the cone forces $q_1,q_2\in\R_+q$. We pass to cones because a cone like $\hA$ is the convex hull of its extreme rays.

\begin{lemma}\label{lem:extreme}
If $(I,X,Y)\in\hP$ whenever $(I,X,Y)$ spans an extreme ray of $\hA$, then $\hA\subseteq\hP$.
\end{lemma}

\begin{proof}
Suppose that $\hA\not\subseteq\hP$; we find a triple $(I,X,Y)$ outside $\hP$ that spans an extreme ray of $\hA$. Let $B$ be the set of $(D,X,Y)\in\hA$ with $\Tr D=1$. Since $\Tr G=4\Tr D$ for a square $G$, the set $B$ is a linear image of the compact convex set of positive squares of trace $4$, and every nonzero point of $\hA$ is a positive multiple of a point of $B$. By Minkowski's theorem \cite[Cor.~18.5.1]{Roc}, $B$ is the convex hull of its extreme points. As $\hP$ is a convex cone, some extreme point $q=(D,X,Y)$ of $B$ lies outside $\hP$, and $q$ spans an extreme ray of $\hA$, because a decomposition $q=q_1+q_2$ in $\hA$ rescales to a convex combination in $B$.

If $D$ were singular, we would have $D=\operatorname{diag}(1,0)$ in a suitable orthonormal basis, and \eqref{eq:F1} would give $X=xD$ and $Y=yD$ with $|x|,|y|\le1$. Then $q$ would be a single mass at a point of the closed bidisk, hence in $\hP$ by Lemma~\ref{lem:masses}. So $D$ is invertible. The linear map $T\mapsto D^{-1/2}TD^{-1/2}$, applied to each coordinate, maps $\hA$ onto $\hA$ and $\hP$ onto $\hP$, because it conjugates squares by $I\otimes D^{-1/2}$ and masses by $D^{-1/2}$. So it sends $q$ to a triple $(I,X',Y')$ that spans an extreme ray of $\hA$ and lies outside $\hP$.
\end{proof}

\subsection{Separable squares suffice}\label{sec:separable}

\begin{figure}[ht]
\centering
\begin{tikzpicture}[conepic,scale=0.9]
 \conepoints
 \foreach \i in {1,2,3}{\draw[outer,thick] (O)--(A\i);}
 \fill[blue!11] (A1)--(A2)--(A3)--cycle;
 \draw[outer] (A1)--(A2)--(A3)--cycle;
 \foreach \i in {1,2}{\draw[inner,thick,dash pattern=on 2.2pt off 1.4pt] (O)--(P\i);}
 \fill[red!20] (P1)--(P2)--(A3)--cycle;
 \draw[inner] (P1)--(P2)--(A3)--cycle;
 \foreach \i in {1,2,3}{\draw[outer,thick] (A\i)--(TA\i);}
 \foreach \i in {1,2}{\draw[inner,thick] (P\i)--(TP\i);}
 \fill (O) circle (1.3pt) node[below] {$0$};
 \node[outer,left] at (TA2) {$\hA$};
 \node[inner,above] at (TP1) {$\hP$};
 \draw[black!55,thin] (0.1,0.5,1)-- ++(1.5cm,0.4cm) node[anchor=west,black,inner sep=2pt] {$\{I\}\times\cA_2$};
 \draw[black!55,thin] (0.17,-0.1,1)-- ++(1.75cm,0.3cm) node[anchor=west,black,inner sep=2pt] {$\{I\}\times\cP_2$};
 \coordinate (p) at (A3);
 \begin{scope}[shift={(0,0,2.15)}]
  \conepoints
  \foreach \i in {1,2,3}{\draw[outer,thick] (O)--(A\i);}
  \fill[blue!11] (A1)--(A2)--(A3)--cycle;
  \draw[outer] (A1)--(A2)--(A3)--cycle;
  \fill[red!20] (P1)--(P2)--(A3)--cycle;
  \draw[inner] (P1)--(P2)--(A3)--cycle;
  \foreach \i in {1,2,3}{\draw[outer,thick] (A\i)--(TA\i);}
  \fill (O) circle (1.3pt);
  \draw[black!55,thin] (0.1,0.5,1)-- ++(1.5cm,0.4cm) node[anchor=west,outer,inner sep=2pt] {positive squares};
  \draw[black!55,thin] (0.17,-0.1,1)-- ++(1.75cm,0.3cm) node[anchor=west,inner,inner sep=2pt] {separable squares};
  \coordinate (f0) at (A3);
  \coordinate (f1) at ({0.62*cos(330)},{0.62*sin(330)},1);
  \draw[line width=2.4pt] (f0)--(f1);
  \node[anchor=north west,inner sep=4pt] at (f0) {the squares of $p$};
 \end{scope}
 \draw[densely dotted,thick] (f0)--(p);
 \fill (p) circle (2.2pt);
 \node[anchor=north west,inner sep=4pt] at (p) {$p=(I,X,Y)$};
 \draw[->,thick] (-1.75,0.2,3.0)--node[left]{$G\mapsto(D,X,Y)$}(-1.75,0.2,1.45);
\end{tikzpicture}
\caption{Above, the positive squares and the separable ones among them; below, their images under $G\mapsto(D,X,Y)$, which are $\hA$ and $\hP$, with their slices at $D=I$. A point $p$ may have several squares, because it need not determine $Z$ and $Z'$. If one of them is separable, then $p\in\hP$; for $p=(I,X,Y)$ on an extreme ray of $\hA$, all of them are. This figure and Figure~\ref{fig:cones} show the situation that the proof excludes: in the end $\hA=\hP$, and no triple $(I,X,Y)$ spans an extreme ray of $\hA$ (Remark~\ref{rem:aposteriori}).}
\label{fig:fibre}
\end{figure}
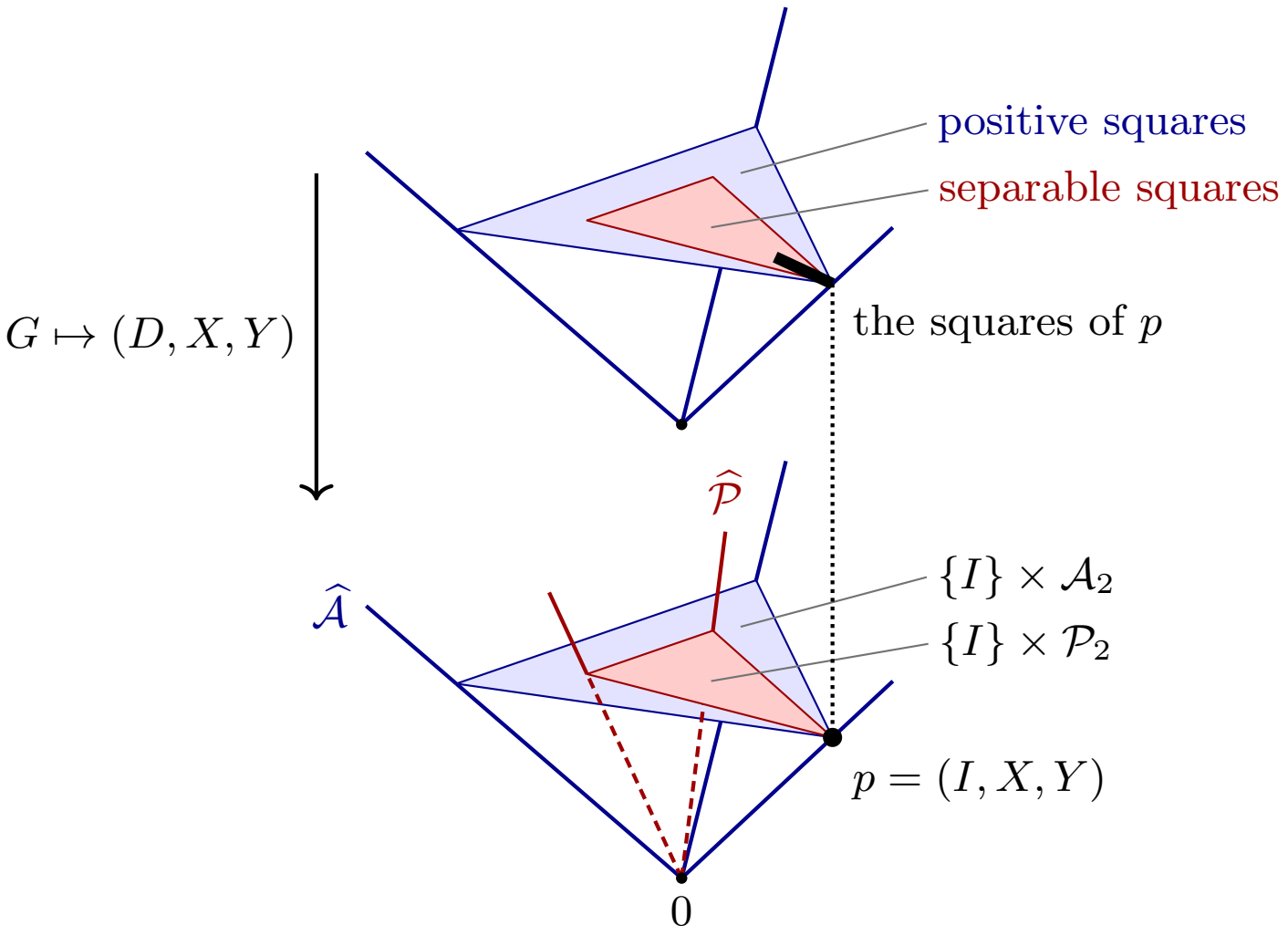

Regard a square $G$ as a matrix on $\C^4\otimes\C^2$, where $\C^4$ is spanned by the vertices and $\C^2$ is the space of the blocks. It is \emph{separable}, in the sense of quantum information theory, if $G=\sum_lc_lc_l^*\otimes P_l$ with $c_l\in\C^4$ and $P_l\ge0$, that is, $G_{ij}=\sum_lc_{l,i}\bar c_{l,j}P_l$. By \eqref{eq:point-mass}, every triple in $\hP$ has a separable square, and the next lemma is the converse (Figure~\ref{fig:fibre}).

\begin{lemma}\label{lem:sep}
If some square for $(D,X,Y)$ is separable, then $(D,X,Y)\in\hP$.
\end{lemma}

\begin{proof}
Let $G$ be this square, and average its repeated blocks: $D=\frac14\sum_iG_{ii}$, $X=\frac12(G_{01}+G_{23})$ and $Y=\frac12(G_{02}+G_{13})$. For $G=\sum_lc_lc_l^*\otimes P_l$ with $c_l\ne0$, this reads $(D,X,Y)=\sum_l(F_l,z_lF_l,w_lF_l)$ with $F_l=\frac14\|c_l\|^2P_l$ and
\[
z_l=\frac{2(c_{l,0}\bar c_{l,1}+c_{l,2}\bar c_{l,3})}{\|c_l\|^2},\qquad
w_l=\frac{2(c_{l,0}\bar c_{l,2}+c_{l,1}\bar c_{l,3})}{\|c_l\|^2}.
\]
Here $|z_l|,|w_l|\le1$, because $2|ab|\le|a|^2+|b|^2$. These are masses at points of the closed bidisk, and Lemma~\ref{lem:masses} moves them to $\T^2$.
\end{proof}

\subsection{From positive partial transpose to separability}\label{sec:ppt}

The \emph{partial transpose} of $G=[G_{ij}]$ is $G^\Gamma=[G_{ij}^T]$, and $G$ is \emph{PPT} if $G^\Gamma\ge0$.

\begin{lemma}\label{lem:ppt}
Every square $G\ge0$ is PPT.
\end{lemma}

\begin{proof}
Reversing the order of the vertices turns $G$ into
\[
\begin{pmatrix}
D&X^*&Y^*&Z^*\\
X&D&Z'^*&Y^*\\
Y&Z'&D&X^*\\
Z&Y&X&D
\end{pmatrix}=[G_{ji}],
\]
whose entrywise complex conjugate is $[\overline{G_{ji}}]=[G_{ij}^T]=G^\Gamma$. Both operations preserve positivity.
\end{proof}

On $\C^3\otimes\C^2$, every positive PPT matrix is separable \cite{Wor,HHH}. Our squares live on $\C^4\otimes\C^2$, where this fails in general, but a product vector in the kernel removes one dimension. Part (b) of the next lemma is known in quantum information theory \cite{KCKL,HLVC}; we include a short proof.

\begin{lemma}\label{lem:kernel}
Let $G\ge0$ be PPT on $\C^4\otimes\C^2$.

\textup{(a)} If $G(c\otimes f)=0$ for some nonzero vectors $c\in\C^4$ and $f\in\C^2$, then $G$ is separable.

\textup{(b)} If $\rank G\le4$, such $c,f$ exist. So $G$ is separable.
\end{lemma}

\begin{proof}
(a) Let $f_0,f_1$ be the standard basis of $\C^2$. Conjugating $G$ by $I\otimes Q$ for a unitary $Q$ on $\C^2$ conjugates $G^\Gamma$ by $I\otimes\bar Q$, so we may take $f=f_0$. In the coordinates $(\C^4\otimes f_0)\oplus(\C^4\otimes f_1)$,
\[
G=\begin{pmatrix}G^{00}&G^{01}\\G^{10}&G^{11}\end{pmatrix},\qquad
G^\Gamma=\begin{pmatrix}G^{00}&G^{10}\\G^{01}&G^{11}\end{pmatrix},
\]
where the $4\times4$ matrix $G^{ab}$ collects the $(a,b)$ entries of the blocks. Now $G(c\otimes f_0)=0$ gives $G^{00}c=G^{10}c=0$. Since $G^\Gamma\ge0$ and $(c\otimes f_0)^*G^\Gamma(c\otimes f_0)=c^*G^{00}c=0$, we get $G^\Gamma(c\otimes f_0)=0$, that is, $G^{01}c=0$. Hence $x=c\otimes f_1$ has
\[
Gx=G^\Gamma x=G^{11}c\otimes f_1.
\]
Put $N=(Gx)(Gx)^*/x^*Gx$, and $N=0$ if $x^*Gx=0$. By the Cauchy--Schwarz inequality for $G$ and for $G^\Gamma$, we get $N\le G$ and $N\le G^\Gamma$. Also $N^\Gamma=N$, because $N$ is a multiple of $(G^{11}c)(G^{11}c)^*\otimes f_1f_1^*$. So $G-N$ is positive and PPT, and it annihilates $c\otimes f_0$ and $c\otimes f_1$. Hence $G-N$ lives on $c^\perp\otimes\C^2\cong\C^3\otimes\C^2$, where it is still PPT and therefore separable. So $G=N+(G-N)$ is separable.

(b) Write $G=E^*E$ with $E:\C^4\otimes\C^2\to\C^4$, which is possible because $\rank G\le4$, and let $L_0,L_1$ be the $4\times4$ matrices of $c\mapsto E(c\otimes f_0)$ and $c\mapsto E(c\otimes f_1)$. Some $f=sf_0+tf_1\ne0$ makes $sL_0+tL_1$ singular: $f=f_0$ if $L_0$ is singular, and otherwise $f=-\lambda f_0+f_1$ for an eigenvalue $\lambda$ of $L_0^{-1}L_1$. A nonzero vector $c$ in the kernel of $sL_0+tL_1$ has $E(c\otimes f)=0$, that is, $G(c\otimes f)=0$.
\end{proof}

\subsection{The squares of an extreme point}\label{sec:points}

From now on $D=I$. We write a square $G\ge0$ as $G=E^*E$ with $E=[E_0\ E_1\ E_2\ E_3]$ as in Lemma~\ref{lem:dilation}, and $E_\sigma=[E_i]_{i\in\sigma}$ for a set $\sigma$ of vertices. Thus $G[\sigma]=E_\sigma^*E_\sigma$ and $\rank G[\sigma]=\dim\ran E_\sigma$. By \eqref{eq:F1}, $\|X\|\le1$ and $\|Y\|\le1$. We begin with the main case.

\begin{lemma}[Rank four]\label{lem:rank}
Let $(I,X,Y)$ span an extreme ray of $\hA$, with $\|X\|<1$ and $\|Y\|<1$. Then every square $G\ge0$ for $(I,X,Y)$ has rank $4$.
\end{lemma}

The idea is that an extreme point admits no perturbations, while a positive matrix with a small kernel admits many.

\begin{proof}
Let $G=E^*E$. For a side $\sigma\in\{01,23,02,13\}$ of the square, $G[\sigma]=\left(\begin{smallmatrix}I&T\\T^*&I\end{smallmatrix}\right)$ with $T\in\{X,Y\}$ is positive definite, because $\|T\|<1$. So
\begin{equation}\label{eq:edge}
\dim\ran E_\sigma=4\qquad\text{for every side }\sigma.
\end{equation}

\emph{Step 1: one of the triangles $G[013]$, $G[023]$ has rank at most $4$.} These are $6\times6$ matrices. Suppose both have rank at least $5$, so that each has a kernel of dimension at most $1$. Consider the directions $h=(\dot D,\dot X,\dot Y,\dot Z)$ with $\dot D$ Hermitian and $\tr\dot D=0$, a real vector space of dimension $3+8+8+8=27$, and let
\[
\dot G[013]=\begin{pmatrix}\dot D&\dot X&\dot Z\\\dot X^*&\dot D&\dot Y\\\dot Z^*&\dot Y^*&\dot D\end{pmatrix},\qquad
\dot G[023]=\begin{pmatrix}\dot D&\dot Y&\dot Z\\\dot Y^*&\dot D&\dot X\\\dot Z^*&\dot X^*&\dot D\end{pmatrix}
\]
be the triangles built from $h$. Let $\cV$ be the space of all $h$ for which $\dot G[013]$ vanishes on the kernel of $G[013]$ and $\dot G[023]$ vanishes on the kernel of $G[023]$. Each of these two conditions consists of at most $12$ real linear equations, so $\dim\cV\ge27-24=3$.

We claim that some $h\in\cV$ has $(\dot D,\dot X,\dot Y)\ne0$. If both triangles are invertible, then $\cV$ contains every direction. Otherwise one of them has a kernel vector $(a,b,c)\ne0$. Here $a\ne0$ and $c\ne0$: for example, $a=0$ would put $(b,c)$ in the kernel of a side, which is positive definite. If $h\in\cV$ has $\dot D=\dot X=\dot Y=0$, then only the corner entries $\dot Z$ and $\dot Z^*$ of $\dot G[013]$ and $\dot G[023]$ remain, so applying these matrices to $(a,b,c)$ gives $\dot Zc=0$ and $\dot Z^*a=0$. Such $\dot Z$ form a complex line, of real dimension $2<\dim\cV$. This proves the claim.

Fix such an $h$, and let $\sigma$ be $013$ or $023$. The Hermitian matrix $\dot G[\sigma]$ vanishes on the kernel of $G[\sigma]$, so it maps the orthogonal complement of the kernel into itself, and there $G[\sigma]$ is positive definite. Hence $G[\sigma]\pm\varepsilon\dot G[\sigma]\ge0$ for small $\varepsilon>0$. These are the triangles for $(I,X,Y,Z)\pm\varepsilon h$, so by Lemma~\ref{lem:glue} the two points $(I,X,Y)\pm\varepsilon(\dot D,\dot X,\dot Y)$ lie in $\hA$. Their sum is $2(I,X,Y)$, so extremality forces $(\dot D,\dot X,\dot Y)\in\R\,(I,X,Y)$. As $\tr\dot D=0$, this means $(\dot D,\dot X,\dot Y)=0$, a contradiction.

\emph{Step 2: one of the triangles $G[012]$, $G[123]$ has rank at most $4$.} Listing the vertices in the order $1,0,3,2$ turns $G$ into
\[
\begin{pmatrix}
I&X^*&Y&Z'\\
X&I&Z&Y\\
Y^*&Z^*&I&X^*\\
Z'^*&Y^*&X&I
\end{pmatrix},
\]
which is a positive square for $(I,X^*,Y)$; its triangles $013$ and $023$ are the triangles $012$ and $123$ of $G$. The same reordering shows that $(D,X,Y)\mapsto(D,X^*,Y)$ is a real-linear bijection of $\hA$, so $(I,X^*,Y)$ spans an extreme ray as well, and Step~1 applies to the new square.

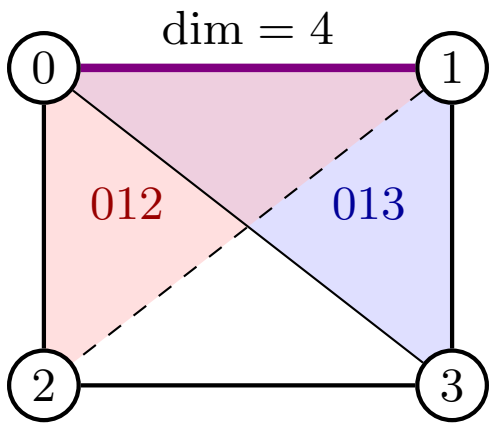
\begin{figure}[ht]
\centering
\begin{tikzpicture}[font=\footnotesize,
  gv/.style={circle,draw,thick,fill=white,inner sep=1pt,minimum size=4.6mm}]
 \fill[blue!25,opacity=0.5] (0,2.1)--(2.7,2.1)--(2.7,0)--cycle;
 \fill[red!25,opacity=0.5] (0,2.1)--(2.7,2.1)--(0,0)--cycle;
 \node[gv] (w0) at (0,2.1) {$0$};
 \node[gv] (w1) at (2.7,2.1) {$1$};
 \node[gv] (w2) at (0,0) {$2$};
 \node[gv] (w3) at (2.7,0) {$3$};
 \draw[line width=1.6pt,violet] (w0)--node[above,black]{$\dim=4$}(w1);
 \draw[thick] (w2)--(w3);
 \draw[thick] (w0)--(w2);
 \draw[thick] (w1)--(w3);
 \draw (w0)--(w3);
 \draw[dashed] (w1)--(w2);
 \node[red!60!black] at (0.55,1.2) {$012$};
 \node[blue!60!black] at (2.15,1.2) {$013$};
\end{tikzpicture}
\caption{A triangle from Step~1 and a triangle from Step~2 share a side.}
\label{fig:triangles}
\end{figure}

\emph{Step 3: $G$ has rank $4$.} Let $\sigma$ be a triangle of rank at most $4$ from Step~1 and $\sigma'$ one from Step~2. Then $\sigma$ omits the vertex $1$ or $2$, and $\sigma'$ omits $0$ or $3$, so $\sigma\cap\sigma'$ is a side and $\sigma\cup\sigma'=\{0,1,2,3\}$ (Figure~\ref{fig:triangles}). By \eqref{eq:edge}, $\ran E_{\sigma\cap\sigma'}$ has dimension $4$; it is contained in $\ran E_\sigma$ and in $\ran E_{\sigma'}$, which have dimension at most $4$. So all three coincide, and $\ran E=\ran E_\sigma+\ran E_{\sigma'}$ has dimension~$4$, that is, $\rank G=4$.
\end{proof}

\begin{lemma}[Norm one]\label{lem:norm-one}
If $\|X\|=1$ or $\|Y\|=1$, then every square $G\ge0$ for $(I,X,Y)$ is separable.
\end{lemma}

\begin{proof}
Exchanging the vertices $1$ and $2$ swaps $X$ and $Y$ and preserves separability, so let $\|X\|=1$. Let $G=E^*E$, and let $U$ be the unitary of Lemma~\ref{lem:dilation}. Take a unit vector $b$ with $\|Xb\|=1$ and put $a=Xb$. Since $E_0^*E_1=X$,
\[
\|E_0a-E_1b\|^2=2-2\Re a^*Xb=0,
\]
so $E_0a=E_1b$. Likewise $E_2a=E_3b$, as $E_2^*E_3=X$.

Suppose first that $a\notin\C b$, and let $\Pi_\zeta$ be the spectral projection of $U$ for the eigenvalue $\zeta$. From $UE_0=E_1$ and $UE_2=E_3$ we get $\Pi_\zeta E_1=\zeta\Pi_\zeta E_0$ and $\Pi_\zeta E_3=\zeta\Pi_\zeta E_2$, so applying $\Pi_\zeta$ to the two equalities above gives
\[
\Pi_\zeta E_0(a-\zeta b)=0,\qquad\Pi_\zeta E_2(a-\zeta b)=0.
\]
Thus all four maps $\Pi_\zeta E_i$ annihilate the nonzero vector $a-\zeta b$ of $\C^2$, so $\Pi_\zeta E_i=v_{\zeta,i}h_\zeta^*$ for a unit vector $h_\zeta\perp a-\zeta b$ and vectors $v_{\zeta,i}$. Since $\sum_\zeta\Pi_\zeta=I$,
\[
G=\sum_\zeta\bigl[(\Pi_\zeta E_i)^*\Pi_\zeta E_j\bigr]_{i,j}
=\sum_\zeta\bigl[v_{\zeta,i}^*v_{\zeta,j}\bigr]_{i,j}\otimes h_\zeta h_\zeta^*.
\]
Each $[v_{\zeta,i}^*v_{\zeta,j}]_{i,j}$ is a positive $4\times4$ matrix, hence a sum of matrices $cc^*$. So $G$ is separable.

Otherwise $a=\lambda b$. Then $E_1b-\lambda E_0b=0$, so $G\bigl((-\lambda,1,0,0)\otimes b\bigr)=0$, and $G$ is separable by Lemmas~\ref{lem:ppt} and~\ref{lem:kernel}(a).
\end{proof}

\begin{proof}[Proof of Theorem~\ref{thm:main}]
By Lemma~\ref{lem:extreme}, it suffices to show $(I,X,Y)\in\hP$ when $(I,X,Y)$ spans an extreme ray of $\hA$. Let $G\ge0$ be a square for $(I,X,Y)$. If $\|X\|=1$ or $\|Y\|=1$, then $G$ is separable by Lemma~\ref{lem:norm-one}. Otherwise $G$ has rank $4$ by Lemma~\ref{lem:rank} and is PPT by Lemma~\ref{lem:ppt}, so it is separable by Lemma~\ref{lem:kernel}(b). In both cases $(I,X,Y)\in\hP$ by Lemma~\ref{lem:sep}.
\end{proof}

\begin{remark}\label{rem:n2}
The size of the blocks enters the proof four times: a singular $D\ne0$ has rank one (Lemma~\ref{lem:extreme}); a map on $\C^2$ that annihilates a nonzero vector has rank at most one (Lemma~\ref{lem:norm-one}); the dimension count (Lemma~\ref{lem:rank}); and Woronowicz's theorem, which fails on $\C^3\otimes\C^3$.
\end{remark}

\begin{remark}\label{rem:aposteriori}
Every element of $\hP$ is a sum of triples $(ff^*,zff^*,wff^*)$ with $f\in\C^2$ and $(z,w)\in\T^2$, so an extreme ray of $\hP$ is spanned by one such triple, in which $D=ff^*$ has rank one. Since $\hA=\hP$, no triple $(I,X,Y)$ spans an extreme ray of $\hA$. So the hypothesis of Lemma~\ref{lem:rank} is never satisfied: within the proof of Theorem~\ref{thm:main}, that lemma is a step in an argument by contradiction.
\end{remark}

\begin{remark}[Quantum information]\label{rem:quantum}
A positive square with $D=I$, normalized, is a state on $\C^4\otimes\C^n$ that passes the positive-partial-transpose test; by Theorem~\ref{thm:main} it can be chosen unentangled for $n=2$, and by Theorem~\ref{thm:matrix-range-threshold} this fails for $n\ge3$.
\end{remark}

\section{Classification}\label{sec:classification}

A projection $p$ of a von Neumann algebra $N$ is \emph{abelian} if $pNp$ is abelian. By the type decomposition \cite[Ch.~V]{Tak}, every von Neumann algebra $M$ is a direct sum
\[
M\cong\bigoplus_{1\le n<\infty}M_n(Z_n)\ \oplus\ \bigl(B(\ell^2)\vt Z_\infty\bigr)\ \oplus\ N,
\]
where the $Z_n$ and $Z_\infty$ are abelian and $N$ has no nonzero abelian projection. Each $Z_n$ is the direct sum of an atomic part, which contributes copies of $M_n(\C)$, and a diffuse part. So $M$ has the form in Theorem~\ref{thm:classification} exactly when $N=0$, $Z_\infty=0$ and $Z_n$ is atomic for every $n\ge3$.

\begin{proof}[Proof of Theorem~\ref{thm:classification}]
\emph{Necessity.} Suppose that $M$ does not have this form. We find a projection $e\in M$ and a diffuse abelian $A$ such that $eMe$ contains $A\vt M_3(\C)$ with unit $e$; then $M$ is not weakly $\Z^2$-stable relative to $B(H)$ by Corollary~\ref{cor:m3-corner}.

If $Z_n$ has a diffuse summand $A$ for some $n\ge3$, let $e$ be the sum of three diagonal matrix units in $M_n(A)$.

If $N\ne0$, we use that in an algebra without abelian projections every projection is the sum of two equivalent projections \cite[Ch.~V]{Tak}. Applying this twice, the unit of $N$ is the sum of four equivalent projections $e_1,\dots,e_4$. Let $e=e_1+e_2+e_3$, so that $eNe\cong M_3(e_1Ne_1)$, and let $A$ be a maximal abelian subalgebra of $e_1Ne_1$. If $p$ were a minimal projection of $A$, then $Ap=\C p$, so every element of $pNp$ would commute with $A$ and hence lie in $A$; thus $pNp=\C p$, and $p$ would be an abelian projection. So $A$ is diffuse.

If $Z_\infty\ne0$, let $e$ be the unit of $B(\ell^2)\vt Z_\infty$. An identification $\ell^2\cong L^2[0,1]\otimes\C^3$ gives a copy of $L^\infty[0,1]\vt M_3(\C)$ in $B(\ell^2)\otimes1\subseteq eMe$ with unit $e$.

\emph{Sufficiency.} Let $M$ have the form in the theorem, and let $U_k,V_k\in M$ be unitaries with $[U_k,V_k]\uwto0$. Their components in each summand satisfy the same condition, and they have commuting approximants: in $M_{n_i}(\C)$ itself, because its unitary group is norm compact and every cluster point of the components is a commuting pair; in $A_1$ trivially; and, for the summand $M_2(A_2)$, in $B(H_2)$, where $H_2$ is the range of its unit, by Theorem~\ref{thm:matrix-range-threshold} and Proposition~\ref{prop:matrix-range-relative-stability}. Here $H_2$ is infinite-dimensional because $A_2$ is diffuse. The direct sums $U_k',V_k'$ of these approximants are commuting unitaries in $B(H)$. Let $p_j$ be the units of the summands. For $\xi,\eta\in H$,
\[
\langle(U_k-U_k')\xi,\eta\rangle=\sum_j\langle(U_k-U_k')p_j\xi,p_j\eta\rangle,
\]
where each term tends to $0$ as $k\to\infty$ and is bounded by $2\|p_j\xi\|\,\|p_j\eta\|$, which is summable over $j$. So $U_k-U_k'\uwto0$ by dominated convergence, and likewise for $V_k$.

\emph{Absolute stability.} If $M$ is weakly $\Z^2$-stable, it is so relative to $B(H)$ and has the form above. If the summand $M_2(A_2)$ were present, then $A_2\cong L^\infty[0,1]$, and commuting approximants in $M$ of the pairs of Proposition~\ref{prop:m2-relative}, extended by $1$ on the other summands, would have components in $M_2(A_2)$ contradicting Proposition~\ref{prop:m2-relative}(2). Conversely, if $M_2(A_2)$ is absent, the approximants constructed above lie in $M$.
\end{proof}

\subsection*{Acknowledgments}

This work was inspired by a talk of Adam Dor-On at the Kyoto Operator Algebra Seminar and by discussions with him. I thank him for his time and for helpful conversations about these results. I also thank my advisor, Narutaka Ozawa, for suggesting the matrix-range formulation and for his guidance throughout this work. I am supported by a Japanese Government (MEXT) Scholarship and thank RIMS, Kyoto University, for its support.

\subsection*{Declaration of generative AI use}

During the preparation of this paper, I used generative AI tools (OpenAI's Astra and Anthropic's Claude) to assist with proof exploration, example construction, TikZ figures, and manuscript editing. I have independently verified and reworked all mathematical arguments and take full responsibility for the content of this paper.

\end{document}